\documentclass[11pt,a4paper]{article}
\usepackage[T1]{fontenc}
\usepackage{lmodern,amsmath,amssymb,amsthm}
\usepackage[margin=28mm]{geometry}
\usepackage[round,authoryear]{natbib}
\setcitestyle{aysep={}}
\usepackage{xurl,hyperref}
\IfFileExists{microtype.sty}{\usepackage{microtype}}{}
\hypersetup{hidelinks,pdfauthor={Sejun Oh},pdftitle={Minimax recovery of finite-index maps from finite coordinate observations under Gaussian covariate shift}}
\theoremstyle{plain}
\newtheorem{theorem}{Theorem}[section]
\newtheorem{proposition}[theorem]{Proposition}
\newtheorem{lemma}[theorem]{Lemma}
\newtheorem{corollary}[theorem]{Corollary}
\theoremstyle{definition}

\theoremstyle{remark}

\numberwithin{equation}{section}
\newcommand{\R}{\mathbb R}
\newcommand{\N}{\mathbb N}
\newcommand{\E}{\mathbb E}
\newcommand{\PP}{\mathbb P}
\newcommand{\Gcal}{\mathcal G}
\newcommand{\dd}{\,\mathrm d}
\newcommand{\norm}[1]{\lVert#1\rVert}
\newcommand{\abs}[1]{\lvert#1\rvert}
\newcommand{\ip}[2]{\langle#1,#2\rangle}
\DeclareMathOperator{\ran}{ran}

\providecommand{\doi}[1]{\url{https://doi.org/#1}}
\newcommand{\arxiv}[1]{\href{https://arxiv.org/abs/#1}{arXiv:\nolinkurl{#1}}}

\begin{document}
\title{Minimax recovery of finite-index maps from finite coordinate observations under Gaussian covariate shift}
\author{Sejun Oh\\[4pt]
\small Department of Mathematics Education, Hongik University\\
\small 94 Wausan-ro, Mapo-gu, Seoul 04066, Republic of Korea\\
\small Corresponding author \href{mailto:soh@hongik.ac.kr}{soh@hongik.ac.kr}\quad
\small ORCID \href{https://orcid.org/0000-0001-9398-2899}{0000-0001-9398-2899}}
\date{}
\maketitle
\begin{abstract}
We study prediction under a change of Gaussian law when only a fixed set of input coordinates is recorded. The scalar response depends on finitely many linear combinations of the input and has bounded derivatives. We impose a sufficiently small positive lower bound on the mean squared derivative in each unit active direction. At each independent training site we observe the leading source coordinates, the response at the full input and all mixed derivatives of orders below $s$ along the recorded directions. A Taylor rule on the span of the observed gradients bounds the squared error by a sampling term and a contribution from omitted coordinates. When the target covariance is $c$ times the source covariance with $0<c<r/(2s)$, the minimax squared prediction error has order $n^{-2s/r}+\lambda_{D+1}$, where $n$ counts sites, $D$ counts recorded coordinates, $r$ is the active dimension, $s$ is the smoothness order and $\lambda_{D+1}$ is the first omitted source eigenvalue. Reflection in a hidden coordinate yields the matching spectral lower bound. Prediction can be consistent even though the active projector cannot be estimated uniformly. The risk decays at a polynomial rate in the number of scalar readings exactly when the target Cameron-Martin space lies in the source space. We determine the exponent for proportional covariances with power-law spectra.
\end{abstract}


\section{Introduction}\label{sec:intro}

Consider a simulation in which the input is a random field and the output is a scalar response. The simulation uses the full field. To limit storage, an archive retains the coefficients of the field along the first $D$ eigenvectors of its training covariance. For a rank-$D$ orthogonal projector $P_0$, the variance retained is $\sum_j\lambda_j\|P_0e_j\|^2$, where $(\lambda_j,e_j)$ are the covariance eigenpairs in decreasing eigenvalue order. The weights lie in $[0,1]$ and sum to $D$. Keeping the first $D$ modes therefore minimizes mean squared projection error. A sensitivity calculation at the time of the run supplies derivatives of the response with respect to the retained coefficients, with the remaining coefficients held fixed. Choosing the modes once allows every run and each subsequent prediction to use the same input channels.

This distinction between the simulated field and its record matters even with exact sensitivities. Changing the sign of a hidden coefficient preserves the Gaussian training law. Two responses related by this reflection can therefore yield statistically indistinguishable records at every sample size. For proportional covariances, the variance of the hidden coefficient under the prediction law sets the scale of the resulting lower bound.

We study $G=h\circ A$, where $A$ maps a Hilbert space onto $\R^r$ with $AA^*=I$ and the link has bounded derivatives through order $s$. A positive gradient-energy threshold in every active direction makes $E=\ran A^*$ intrinsic to $G$. How accurately can one predict $G$ under a second Gaussian law, and how should a fixed number of scalar readings be divided between sites and coordinates?

Theorem~\ref{thm:finite} separates prediction from identification. The span of the recorded gradients suffices for a Taylor predictor, although the full active projector has a worst-case estimation error bounded away from zero. The largest directional ratio of target to source variance controls the sampling error. The residual covariances control the loss from omitted coordinates. For proportional covariances in the smoothness-dominated regime both contributions admit matching lower bounds. Corollary~\ref{cor:budget} gives the allocation exponent for power-law spectra within this measurement design.

\subsection{Related work}
\citet[Theorem 3.2]{cohenridge} recover a ridge function on a finite-dimensional domain from point queries. \citet{fornasier} use chosen point evaluations to recover functions of several unknown linear parameters and give bounds that depend on the geometry of the active map. Their designs can probe directions away from a fixed subspace. In our passive experiment, the response is evaluated at a random full input, and the coordinates and derivatives recorded at that input lie in a prescribed spectral space. This restriction creates a symmetry that survives every sample size.

Adcock, Griebel and Maier (\href{https://arxiv.org/abs/2410.23440v4}{2026, arXiv:2410.23440v4}) bound the error of learning Lipschitz operators under a Gaussian measure from finitely many potentially adaptive linear measurements. Their width bounds for Gaussian Sobolev classes and related classes of Lipschitz operators exhibit a curse of sample complexity. Here the active rank and smoothness are fixed, the input record is prescribed, and a second Gaussian law determines prediction loss. \citet{luo} analyze dimension reduction for derivative-informed operator learning and distinguish errors in the reduced spaces from errors in the learned approximation. Our lower bound asks whether two different active projectors are distinguishable from restricted derivatives at all.

\citet{kriegsonnleitner} characterize Sobolev recovery on bounded domains through moments of the distance to the sampling set. \citet{kriegprojections} study sampling projections in the uniform norm, and \citet{adcock} study i.i.d.\ point values for holomorphic functions under product Jacobi measures. On unbounded domains, Gaussian nearest-neighbour moments \citep{liitiainen} and distortion mismatch for quantizers \citep{graf} show how tail integrability affects approximation. Viel (\href{https://arxiv.org/abs/2605.16027}{2026, arXiv:2605.16027}) studies local polynomial matching to estimate a target expectation under a change of measure.

\citet{ma} study noisy regression under covariate shift in reproducing kernel Hilbert spaces. \citet{dehoop} quantify the dependence of linear operator learning on training and testing regularity. \citet{zamolodtchikov} studies noisy nonparametric regression with source and target samples through a transfer function. Our source and target laws are fixed throughout each minimax experiment. Neither a density ratio in the ambient space nor equivalence of the two laws is assumed.

\citet{kundu} study active subspaces for Hilbert-space inputs. Nobile, Raviola and Tempone (\href{https://arxiv.org/abs/2609.08940}{2026, arXiv:2609.08940}, Theorem~3.1) give an exact finite-rank recovery result from whole gradients. In our full-jet benchmark the first derivatives likewise reveal $E$ except on an event of exponentially small probability. The benchmark measures sites and supplies a lower bound for the finite experiment. In the latter only $\Pi_D E$ is accessible to the predictor. The two experiments separate the obstruction due to Gaussian tails from the loss of active directions in a finite record.

\subsection{Outline}
Section~\ref{sec:model} states the finite-coordinate bounds, works out an allocation example and introduces the full-jet benchmark. Section~\ref{sec:upper} constructs the predictors and proves Theorem~\ref{thm:finite} and Corollary~\ref{cor:budget}. The construction in Section~\ref{sec:baseline} underlies the reflection argument and the lower bounds in Section~\ref{sec:lower}. Section~\ref{sec:cm} completes the benchmark proof. Section~\ref{sec:examples} illustrates the role of the input laws. Appendix~\ref{app:lean} describes the formal verification.

\section{Gaussian recovery experiments and risk bounds}\label{sec:model}
Let $H$ and $Y$ be real separable Hilbert spaces, with $Y\ne\{0\}$. Fix integers $r,s\ge2$ with $\dim H\ge r$. Let $P=N(0,C_s)$ and $Q=N(0,C_t)$ be centered Gaussian Borel probability measures on $H$, and assume their covariance operators are injective. These operators are positive, self-adjoint and trace class \citep{bogachev}. The laws, $r$, $s$, and the positive parameters $M,\gamma$ are fixed throughout the minimax problem. Constants in rate estimates may depend on these quantities, but not on $n$ or on a member of the function class.

For a $C^s$ map $h:\R^r\to Y$, write
\[
 \norm{h}_{C_b^s}=\max_{0\le j\le s}\sup_{z\in\R^r}\norm{D^j h(z)},
\]
where $D^0h=h$ and higher derivatives carry the multilinear operator norm. Let $\Gcal=\Gcal(P;r,s,M,\gamma)$ consist of the maps $G=h\circ A$ such that
\begin{equation}\label{eq:class}
 AA^*=I_{\R^r},\quad \norm{h}_{C_b^s}\le M,\quad
 \int_H\norm{DG(x)v}^2\,P(\dd x)\ge\gamma\norm v^2
 \quad(v\in E),\quad E=\ran A^*.
\end{equation}
The last condition is equivalently $K_G\succeq\gamma P_E$, where $K_G=\E_P[DG(X)^*DG(X)]$ and $P_E$ is the orthogonal projector onto $E$. Since $DG(x)$ vanishes on $E^\perp$, it also implies $\ran K_G=E$. Hence the active subspace is intrinsic to $G$, even though the coordinates given by $A$ need not be unique.

Define the Cameron-Martin spaces and the worst variance ratio by
\begin{equation}\label{eq:cmratio}
 H_s=\ran C_s^{1/2},\quad H_t=\ran C_t^{1/2},\quad
 \tau_* =\sup_{v\in H\setminus\{0\}}
 \frac{\ip{C_t v}{v}}{\ip{C_s v}{v}}\in(0,\infty].
\end{equation}
Their Hilbert norms are $\norm{C_s^{1/2}u}_{H_s}=\norm u$ and similarly for $H_t$. We use the conventions $1/\infty=0$ and $b\tau_*<1$ only when $\tau_*<\infty$.

An explicit threshold ensures that \eqref{eq:class} admits the alternatives needed for sharp lower bounds. Put $d=r-1$, $\lambda=\norm{C_s}>0$, and define the $d\times d$ matrix
\begin{align}
 B_\lambda(j,k)&=\frac12\left(e^{-\lambda(j-k)^2/2}-e^{-\lambda(j+k)^2/2}\right)\quad(1\le j,k\le d),\label{eq:gram}\\
 \nu&=\min\{1,\lambda_{\min}(B_\lambda)\},\quad
 L=1+\sum_{j=1}^d(j^2+1)^{s/2},\quad
 \gamma_* =\frac{M^2\nu}{128L^2}.\label{eq:threshold}
\end{align}
Lemma~\ref{lem:baseline} proves $\nu>0$ and derives the factor $128$ from the baseline normalization and a margin for perturbations.

\subsection{Recovery from finitely many coordinates}\label{sec:finite}
For the finite experiment take $H$ infinite dimensional and $Y=\R$. Fix an orthonormal eigenbasis $(e_j)$ of $C_s$, with $\lambda_1\ge\lambda_2\ge\cdots>0$. Resolve ties before taking data. Write $S_D=\operatorname{span}\{e_1,\ldots,e_D\}$, $\Pi_D=P_{S_D}$ and $U_D=I-\Pi_D$. For integers $n,D\ge r$ draw independent $X_i\sim P$. At the actual input $X_i$ record the $D$ coordinates of $\Pi_D X_i$ and the scalars
\begin{equation}\label{eq:finiteobs}
 G(X_i),\qquad
 D^jG(X_i)[e_{k_1},\ldots,e_{k_j}],\quad
 1\le j<s,\quad 1\le k_1\le\cdots\le k_j\le D .
\end{equation}
The remaining training coordinates are latent. The response is evaluated at $X_i$ itself. At prediction time the first $D$ coordinates of an independent $x\sim Q$ are available. The source covariance, its basis and the class parameters are known. Each coordinate reading, function value and mixed derivative in \eqref{eq:finiteobs} costs one exact scalar observation. Symmetry and the count of multisets give the per-site and total costs
\begin{equation}\label{eq:actualcost}
 L_D=D+\binom{D+s-1}{s-1},\qquad B(n,D)=nL_D+D .
\end{equation}
The last $D$ readings give the cost of one prediction. For $s=2$ each training site costs $2D+1$ readings.

Write $Z_{n,D}$ for the entire training record, including the input coordinates. A learner draws a state $W$ from a Markov kernel $\kappa(Z_{n,D},\cdot)$ and applies a prediction rule $a$ to $W$ and the recorded coordinates of an independent test point $x\sim Q$. Define
\begin{equation}\label{eq:finrisk}
 R_{n,D}^{\rm fin}=\inf_{a,\kappa}\sup_{G\in\Gcal}
 \E\bigl|a(W,\Pi_D x)-G(x)\bigr|^2 .
\end{equation}
The infimum ranges over all such state spaces, kernels and jointly measurable rules. The expectation includes the training sites, the randomization and the test point. Put $t_D=\|U_DC_tU_D\|$. For $B$ large enough to admit a design, set
\[
 \mathcal R(B)=\min_{\substack{n,D\ge r\\ B(n,D)\le B}} R_{n,D}^{\rm fin}.
\]
The integers $n,D$ are fixed before sampling. This minimum compares allocations within the leading-coordinate experiment \eqref{eq:finiteobs}.

For comparison, let $R_n$ denote the risk when all training inputs, their full derivatives through order $s-1$ (including the values) and the full test input are available. Section~\ref{sec:benchmark} gives its precise definition and bounds. In the comparison below both risks refer to the same scalar class.

\begin{theorem}[Risk from finite coordinate observations]\label{thm:finite}
Assume $0<\gamma\le\gamma_*$ with $\gamma_*$ as in \eqref{eq:threshold}. The constants below are independent of $n,D$ and the active space.
\begin{enumerate}
\item Put $q=\gamma/M^2$. For $0<b\le 2s/r$ with $b\tau_*<1$,
\begin{equation}\label{eq:finiteupper}
 R_n\le R_{n,D}^{\rm fin}
 \le C_b n^{-b}+2M^2r(\lambda_{D+1}+t_D)
       +4M^2r e^{-q\lfloor n/r\rfloor}.
\end{equation}
The lower comparison $R_n\le R_{n,D}^{\rm fin}$ holds for every covariance pair.
\item For every target covariance and any estimator $\widehat P$ of the active projector from the training observations,
\begin{equation}\label{eq:projbarrier}
 \sup_{G\in\Gcal}\E\|\widehat P-P_E\|\ge\tfrac12 .
\end{equation}
\item If $C_t=cC_s$ with $c>0$, then $R_{n,D}^{\rm fin}\ge k_c\lambda_{D+1}$ for a constant $k_c>0$. If $0<c<r/(2s)$, the joint order is
\begin{equation}\label{eq:sharpfinite}
 R_{n,D}^{\rm fin}\asymp n^{-2s/r}+\lambda_{D+1}.
\end{equation}
\end{enumerate}
\end{theorem}
The obstruction in \eqref{eq:projbarrier} is uniform over the class for each finite $D$. When $\tau_*<\infty$, \eqref{eq:finiteupper} gives consistent prediction as both $n$ and $D$ tend to infinity, since $t_D\le\tau_*\lambda_{D+1}$.

\begin{corollary}[Allocation of a scalar observation budget]\label{cor:budget}
Under the hypotheses of Theorem~\ref{thm:finite}, a positive polynomial decay bound on $\mathcal R(B)$ exists if and only if $H_t\subseteq H_s$. Suppose further that $C_t=cC_s$ and $\lambda_j\asymp j^{-\beta}$ with $\beta>1$. Set $\alpha=\min\{2s/r,1/c\}$. Then
\begin{equation}\label{eq:budgetrate}
 \lim_{B\to\infty}\frac{-\log(\mathcal R(B)/M^2)}{\log B}
     =\frac{\alpha\beta}{\beta+(s-1)\alpha}.
\end{equation}
If $c<r/(2s)$, then $\mathcal R(B)\asymp B^{-\alpha\beta/(\beta+(s-1)\alpha)}$.
\end{corollary}

\paragraph{Allocating a fixed budget.}
Take $r=s=2$, $C_t=cC_s$ with $0<c<1/2$, and $\lambda_j\asymp j^{-2}$. Under the hypotheses of Theorem~\ref{thm:finite}, each site contributes $D$ input coordinates, one value and $D$ first derivatives. Including the test coordinates, we obtain
\begin{equation}\label{eq:allocationexample}
 B(n,D)=n(2D+1)+D,\qquad
 R_{n,D}^{\rm fin}\asymp n^{-2}+D^{-2}.
\end{equation}
Choose $n=D=m$, where $m$ is the largest integer with $2m^2+2m\le B$. Then $m\asymp B^{1/2}$ and the squared risk is of order $B^{-1}$. Conversely, every feasible allocation satisfies
\[
 n^{-2}+D^{-2}\ge\frac{2}{nD}\ge\frac{4}{B}.
\]
Thus $\mathcal R(B)\asymp B^{-1}$. Increasing the number of sites alone leaves a spectral error of order $D^{-2}$, even with exact first derivatives in every recorded direction.

\subsection{Full-jet benchmark}\label{sec:benchmark}
We now allow the general spaces $H$ and $Y$ of \eqref{eq:class}. The benchmark supplies a lower bound on the error attainable with a finite record. Its observations are
\begin{equation}\label{eq:data}
 \mathcal D_n(G)=\bigl(X_i,J^{s-1}G(X_i)\bigr)_{i=1}^n,
 \quad J^{s-1}G(x)=(D^jG(x))_{j=0}^{s-1},\quad X_i\overset{\mathrm{iid}}\sim P.
\end{equation}

One site consists of an independent source draw, the function value there, and each exact Fr\'echet derivative through order $s-1$ supplied as a whole multilinear operator. The active dimension $r$ and the source covariance $C_s$ are known to the learner. In infinite dimension even the first derivative can carry infinitely many scalar coordinates. The full-jet benchmark counts source sites. The first derivatives identify $E$ when their adjoint ranges span $E$. Lemma~\ref{lem:recovery} bounds the probability that this span is proper, and Proposition~\ref{prop:upper} includes its contribution to the expected squared error.

We allow arbitrary randomized measurable recovery rules. More precisely, a rule consists of a measurable state space $\mathsf Z$, a jointly measurable evaluation map $a:\mathsf Z\times H\to Y$, and a Markov kernel $\kappa$ from the data space into $\mathsf Z$. The jet space is equipped with the Borel sigma-field of its operator-norm topology. The squared minimax risk is
\begin{equation}\label{eq:risk}
 R_n=\inf_{(\mathsf Z,a,\kappa)}\ \sup_{G\in\Gcal}
 \E_{X_1,\ldots,X_n}\int_{\mathsf Z}\int_H
 \norm{a(z,x)-G(x)}^2\,Q(\dd x)\,
 \kappa(\mathcal D_n(G),\dd z).
\end{equation}
Deterministic jointly measurable predictors are included by taking the state to be the data and the kernel to be a Dirac measure. The definition also includes randomized output functions whenever their evaluation has a jointly measurable representation. The zero rule gives $R_n\le M^2$ when the class is nonempty.

\begin{theorem}[Full-jet benchmark under Gaussian shift]\label{thm:main}
Assume the setting above and $0<\gamma\le\gamma_*$. Then $\Gcal$ is nonempty and $0<R_n\le M^2$ for every $n\ge1$. The risk satisfies the following bounds.
\begin{enumerate}
\item For every $b$ with $0<b\le2s/r$ and $b\tau_*<1$, there is $C_b<\infty$ such that
\begin{equation}\label{eq:mainupper}
 R_n\le C_b n^{-b}\qquad(n\ge r).
\end{equation}
\item There is $c_0>0$ such that $R_n\ge c_0n^{-2s/r}$ for all $n\ge1$. For every $b>1/\tau_*$, there is $c_b>0$ such that
\begin{equation}\label{eq:maintail}
 R_n\ge c_b n^{-b}\qquad(n\ge1).
\end{equation}
\item The logarithmic rate exponent is
\begin{equation}\label{eq:mainlimit}
 \lim_{n\to\infty}\frac{-\log(R_n/M^2)}{\log n}
 =\min\left\{\frac{2s}{r},\frac1{\tau_*}\right\}.
\end{equation}
\item There exist $b>0$, $C<\infty$ and $n_0$ with $R_n\le Cn^{-b}$ for all $n\ge n_0$ if and only if $H_t\subseteq H_s$.
\item If $\tau_*<r/(2s)$, there are $c,C>0$ such that
\begin{equation}\label{eq:sharp}
 cn^{-2s/r}\le R_n\le Cn^{-2s/r}\qquad(n\ge r).
\end{equation}
\end{enumerate}
\end{theorem}
For $r/(2s)\le\tau_*<\infty$, \eqref{eq:mainlimit} determines the power of $n$ up to subpolynomial factors. At $\tau_*=\infty$ the exponent is zero, excluding every positive polynomial upper bound.

\begin{corollary}[Full-jet site threshold]\label{cor:sites}
Under the hypotheses of Theorem~\ref{thm:main}, let $0<\varepsilon<1$ and define the site count for relative root-mean-square accuracy by
\[
 n_{\rm jet}(\varepsilon)=\min\{n\in\N:n\ge1,\ R_n\le M^2\varepsilon^2\},
 \qquad \min\varnothing=\infty .
\]
If $\tau_*<\infty$, then
\begin{equation}\label{eq:siteexponent}
 \lim_{\varepsilon\downarrow0}\frac{\log n_{\rm jet}(\varepsilon)}
      {\log(1/\varepsilon)}
 =\max\{r/s,\,2\tau_*\}.
\end{equation}
If $\tau_*<r/(2s)$, then $n_{\rm jet}(\varepsilon)\asymp\varepsilon^{-r/s}$ as $\varepsilon\downarrow0$. A polynomial upper bound on $n_{\rm jet}(\varepsilon)$ in $1/\varepsilon$ exists if and only if $H_t\subseteq H_s$.
\end{corollary}
\begin{proof}
A recovery rule may discard extra sites, so $R_n$ is nonincreasing. Suppose $\tau_*<\infty$ and put $\alpha=\min\{2s/r,1/\tau_*\}>0$. For $0<u<\alpha$, \eqref{eq:mainlimit} gives
\[
 n^{-(\alpha+u)}\le R_n/M^2\le n^{-(\alpha-u)}
\]
for all sufficiently large $n$. Thus $R_n\to0$, and positivity of every $R_n$ implies that the first crossing $n_{\rm jet}(\varepsilon)$ tends to infinity as $\varepsilon\downarrow0$. For all sufficiently small $\varepsilon$, the lower bound at that crossing and the upper bound at the integer on the right give
\[
 \varepsilon^{-2/(\alpha+u)}\le n_{\rm jet}(\varepsilon)
 \le\left\lceil\varepsilon^{-2/(\alpha-u)}\right\rceil .
\]
Taking logarithms, dividing by $\log(1/\varepsilon)$ and sending $u$ to zero yields \eqref{eq:siteexponent}, since $2/\alpha=\max\{r/s,2\tau_*\}$. Inverting the two-sided bound \eqref{eq:sharp} in the same way gives the sharp order in the strict subcritical case.

If $H_t\subseteq H_s$, Lemma~\ref{lem:douglas} gives $\tau_*<\infty$, and the preceding upper estimate gives a polynomial site bound. Conversely, suppose $n_{\rm jet}(\varepsilon)\le C\varepsilon^{-p}$ for some $C,p>0$ and all sufficiently small $\varepsilon$. For large $n$, choose $\varepsilon=(C/n)^{1/p}$. Then $n_{\rm jet}(\varepsilon)\le n$, so monotonicity gives $R_n/M^2\le(C/n)^{2/p}$. Part~4 of Theorem~\ref{thm:main} implies $H_t\subseteq H_s$.
\end{proof}

\section{Recovery rules and finite-coordinate bounds}\label{sec:upper}
The full gradients and their projections generate the two spaces used below. After controlling the chance of missing a direction, we derive the sampling estimate and then account for the unobserved coordinates in Section~\ref{sec:finiteproof}. The upper bounds use only $\gamma>0$. The restriction $\gamma\le\gamma_*$ enters the lower bounds.

\subsection{Exact recovery of the active range}
For $G\in\Gcal$, set
\[
 V_m=\sum_{i=1}^m\ran DG(X_i)^*\subseteq E,
 \qquad q=\gamma/M^2.
\]
Nonemptiness implies $0<q\le1$.
\begin{lemma}\label{lem:recovery}
For every $m\ge r$,
\begin{equation}\label{eq:recovery}
 \PP(V_m\ne E)\le r\exp\bigl(-q\lfloor m/r\rfloor\bigr).
\end{equation}
\end{lemma}
\begin{proof}
Suppose the current span $V$ is a proper subspace of $E$ and let $u\in E\cap V^\perp$ be a unit vector. For an independent $X\sim P$, the excitation and derivative bounds give
\[
 \gamma\le\E\norm{DG(X)u}^2
 \le M^2\PP(DG(X)u\ne0).
\]
On the event $DG(X)u\ne0$, the range of $DG(X)^*$ cannot be contained in $V$. Thus each new sample increases the dimension with conditional probability at least $q$, as long as the span is proper. One may select $u$ measurably by projecting the first suitable vector of a fixed basis of $E$ onto $V^\perp$ and normalizing. Here $E$ is fixed for this probability argument.

Divide the first $r\ell$ samples, where $\ell=\lfloor m/r\rfloor$, into $r$ successive blocks of size $\ell$. Conditional on the span at the start of a block being proper, the probability that the whole block produces no increase is at most $(1-q)^\ell\le e^{-q\ell}$. If the final span is proper, at least one of the $r$ blocks has produced no increase while the span was proper. A union bound proves \eqref{eq:recovery}.
\end{proof}

For $0<\delta<1$, a sufficient number of sites for exact identification of $E$ with probability at least $1-\delta$, uniformly over $\Gcal$, is
\[
 m_\delta=r\left\lceil\frac{M^2}{\gamma}\log\frac{r}{\delta}\right\rceil .
\]
Indeed, $m\ge m_\delta$ makes the right-hand side of \eqref{eq:recovery} at most $\delta$. This confidence level concerns the recovered subspace. The risk in \eqref{eq:risk} averages the squared prediction error over the sites and any randomization of the rule.

\subsection{A measurable rule from the observed jets}
We give a basis-free construction so that the rule is defined on the entire data space, including data for which the active subspace is not recovered. Fix $n\ge r$, let $N=r\lfloor n/r\rfloor$, and use the first $N$ observations. Write a generic data set as $D=((x_i,L_i^{(j)}))$, where $L_i^{(1)}:H\to Y$. Define
\[
 F_D:Y^N\to H,\qquad F_D(y)=\sum_{i=1}^N (L_i^{(1)})^*y_i.
\]
Choose a fixed countable dense sequence $(y^{(\ell)})_{\ell\ge1}$ in $Y^N$ and put, with $0/0=0$,
\begin{equation}\label{eq:score}
 d_D(x,x')^2=
 \sup_{\ell\ge1}
 \frac{\abs{\ip{F_D(y^{(\ell)})}{x-x'}}^2}
 {\norm{C_s^{1/2}F_D(y^{(\ell)})}^2}.
\end{equation}
This is a measurable function with values in $[0,\infty]$. The same supremum is obtained over all $y\in Y^N$: for a finite upper bound $a$, the defining inequalities
\[
 \abs{\ip{F_D(y)}{x-x'}}^2\le a\norm{C_s^{1/2}F_D(y)}^2
\]
extend from a dense sequence by continuity. On actual observations, $\ran F_D=V_N$. Thus, on $V_N=E$ and for any coisometric representation of $G$,
\begin{equation}\label{eq:scoreidentity}
 d_D(x,x')^2
 =\sup_{v\in E\setminus\{0\}}
 \frac{\abs{\ip v{x-x'}}^2}{\ip{C_s v}v}
 =\norm{\Gamma_s^{-1/2}A(x-x')}^2,
 \qquad \Gamma_s=AC_sA^*.
\end{equation}
Here $\Gamma_s$ is positive definite because $C_s$ is injective. The last equality is the finite-dimensional dual formula for a positive quadratic form.

Let $i(D,x)$ be the smallest index minimizing $d_D(x,x_i)^2$. Finite comparisons of extended-real measurable functions show that this index is measurable, even if some or all scores are infinite. Set
\begin{align}
 T_D(x)&=\sum_{j=0}^{s-1}\frac1{j!}
 L_{i(D,x)}^{(j)}[x-x_{i(D,x)},\ldots,x-x_{i(D,x)}],\label{eq:taylor}\\
 \widehat G_D(x)&=\Pi_K(T_D(x)),\qquad
 K=M\max\{1,\norm{C_s}^{s/2}\},\label{eq:predictor}
\end{align}
where the order-zero term is the observed value and $\Pi_K$ is the metric projection onto the closed radius-$K$ ball of $Y$. The evaluation in \eqref{eq:taylor} is continuous in each multilinear map and its arguments. Hence \eqref{eq:predictor} is an admissible jointly measurable rule. It uses only the source covariance and the observed jets.

For its analysis write
\[
 Z=\Gamma_s^{-1/2}AX,\qquad
 g(z)=h(\Gamma_s^{1/2}z),\qquad
 T=\Gamma_s^{-1/2}AC_tA^*\Gamma_s^{-1/2}.
\]
Under $P$, $Z$ has law $N(0,I_r)$. Under $Q$, its covariance is $T$. Since $\norm{\Gamma_s^{1/2}}\le\norm{C_s}^{1/2}$, the derivatives of $g$ through order $s$ are bounded by $K$, including order zero. Also,
\begin{equation}\label{eq:Tbound}
 T\preceq\tau_*I_r\qquad(\tau_*<\infty).
\end{equation}
On $V_N=E$, the chosen point minimizes the Euclidean distance from $Z$ to $Z_i=\Gamma_s^{-1/2}AX_i$. Taylor's theorem and the nonexpansiveness of $\Pi_K$ give
\begin{equation}\label{eq:error}
 \norm{\widehat G_D(x)-G(x)}^2
 \le4K^2\min\left\{\min_{1\le i\le N}\norm{z-Z_i}^{2s},1\right\},
 \quad z=\Gamma_s^{-1/2}Ax.
\end{equation}
Indeed the Taylor error is at most $K\norm{z-Z_i}^s/s!$, and both the projected prediction and $g(z)$ lie in the radius-$K$ ball. On the complementary event, the bound $4K^2$ holds without any further condition.

\subsection{Gaussian nearest-neighbour control}
Let $p_r(z)=(2\pi)^{-r/2}e^{-\norm z^2/2}$ and $\rho(z)=(1+\norm z)^{-1}$.
\begin{lemma}\label{lem:nearest}
Let $Z_1,\ldots,Z_N$ be iid $N(0,I_r)$ and put $D_N(z)=\min_i\norm{z-Z_i}$. For $0<b\le2s/r$, there is a constant $C=C(r,s,b)$ such that
\begin{equation}\label{eq:nearest}
 \E\min\{D_N(z)^{2s},1\}
 \le C N^{-b}p_r(z)^{-b}(1+\norm z)^{rb}
 \quad(z\in\R^r,\ N\ge1).
\end{equation}
If $Z\sim N(0,T)$ and $0\prec T\preceq\tau I_r$ with $b\tau<1$, the right-hand side is integrable in $Z$, with an integral bounded by $C' N^{-b}$ uniformly over such $T$.
\end{lemma}
\begin{proof}
For $\norm{u-z}\le t\le\rho(z)$, one has
\[
 p_r(u)\ge p_r(z)\exp(-\norm z\,t-t^2/2)\ge e^{-3/2}p_r(z).
\]
Consequently $\PP(Z_1\in B(z,t))\ge c_rp_r(z)t^r$ and
\[
 \PP(D_N(z)>t)\le\exp(-c_rNp_r(z)t^r)
 \quad(0<t\le\rho(z)).
\]
Integrating the tail of $\min\{D_N(z)^{2s},1\}$ and bounding the remaining part by its value at $\rho(z)$ yields
\[
 \E\min\{D_N(z)^{2s},1\}
 \le\min\{1,C(Np_r(z))^{-2s/r}\}
       +e^{-c_rNp_r(z)\rho(z)^r}.
\]
For $u>0$ and $0<b\le a$, $\min\{1,Cu^{-a}\}\le C_bu^{-b}$. The inequality $e^{-u}\le C_bu^{-b}$ treats the second term and proves \eqref{eq:nearest}.

For the final assertion write $Z=T^{1/2}W$, where $W\sim N(0,I_r)$. Then $\norm Z\le\sqrt\tau\norm W$, and the required expectation is bounded by a constant times
\[
 \E\left[e^{b\tau\norm W^2/2}
              (1+\sqrt\tau\norm W)^{rb}\right]<\infty.
\]
The strict inequality $b\tau<1$ gives the Gaussian integrability. No lower bound on the smallest eigenvalue of $T$ is used.
\end{proof}

\begin{proposition}\label{prop:upper}
For any nonempty class \eqref{eq:class} with $\gamma>0$, and every $0<b\le2s/r$ with $b\tau_*<1$, the rule \eqref{eq:predictor} satisfies
\begin{equation}\label{eq:explicitupper}
 \sup_{G\in\Gcal}\E\norm{\widehat G-G}_{L^2(Q;Y)}^2
 \le C_b N^{-b}+4K^2r e^{-q\lfloor N/r\rfloor},
 \quad N=r\lfloor n/r\rfloor.
\end{equation}
In particular, \eqref{eq:mainupper} holds for $n\ge r$.
\end{proposition}
\begin{proof}
On the recovery event, use \eqref{eq:error}, \eqref{eq:Tbound} and Lemma~\ref{lem:nearest}. The event indicator can be dropped from this nonnegative upper bound before taking expectation. Therefore the same samples may be used for both subspace recovery and approximation. Independence between these two steps is not required. On the failure event use $4K^2$ and Lemma~\ref{lem:recovery}. All constants are uniform over $A$ and $h$. Finally $N\ge n/2$ for $n\ge r$, and the exponential term is bounded by a constant times $n^{-b}$.
\end{proof}

For an absolute squared-error target $0<\eta<M^2$, fix an admissible $b$ in Proposition~\ref{prop:upper}. With $n=rk$ sites, it suffices to choose an integer $k\ge1$ such that
\[
 rk\ge(2C_b/\eta)^{1/b},
 \qquad qk\ge\log(8K^2r/\eta).
\]
Each term in \eqref{eq:explicitupper} is then at most $\eta/2$. Both conditions use the same $rk$ sites. The constant $C_b$ depends on the fixed model parameters.

\subsection{Prediction from the observed coordinates}\label{sec:finiteproof}
\begin{proof}[Proof of Theorem~\ref{thm:finite}]
The full observation at a site determines \eqref{eq:finiteobs} and its recorded coordinates. A full-information learner can implement any finite rule, giving the comparison with $R_n$.

Let $F=\Pi_D E$, of dimension $k\le r$. Form the span $\widehat F$ of the recorded gradient vectors in $S_D$. Then $\widehat F=\Pi_D V_n$, so on $V_n=E$ it equals $F$, even when projection lowers the rank. For prediction at $\Pi_D x$ choose the smallest index minimizing $\|P_{\widehat F}\Pi_D(x-X_i)\|$. At this site use the Taylor polynomial of order $s-1$ in the increment $\Pi_D(x-X_i)$ and clip its scalar output to $[-M,M]$. Multilinearity expresses the polynomial in the recorded derivatives. This is a measurable finite-dimensional rule. Gram-Schmidt applied to the recorded gradients, skipping zero residuals, gives the span projector on each rank stratum, and the index minimizes a finite list of scores.

Define $I$ by the same nearest-neighbour rule with the fixed space $F$. On $V_n=E$ the actual index equals $I$. Put $z=X_I+\Pi_D(x-X_I)$. For $v\in S_D$ we have $\|Av\|=\|P_Ev\|\le\|P_Fv\|$, since $v-P_Fv$ is orthogonal to $\Pi_D E$ and hence to $E$. Taylor's formula for the link along $A\Pi_D(x-X_I)$ bounds the clipped polynomial's error at $z$ by
\[
 \min\{2M,(M/s!)\|P_F(x-X_I)\|^s\}.
\]
The error in replacing $z$ by $x$ is at most $M\|AU_D(x-X_I)\|$. Square the sum using $(u+v)^2\le2u^2+2v^2$ and drop the success-event indicator from the two nonnegative upper bounds. The complement contributes at most $4M^2r\exp(-q\lfloor n/r\rfloor)$ by Lemma~\ref{lem:recovery}.

For $k>0$ the source covariance $\Gamma$ compressed to $F$ is positive definite. The unwhitened nearest distance used by $I$ satisfies
\[
 \min_i\|P_F(x-X_i)\|\le\|\Gamma^{1/2}\|\,\min_i\|\Gamma^{-1/2}P_F(x-X_i)\|.
\]
Indeed the point minimizing the right-hand distance is a candidate on the left. In coordinates on $F$ the whitened training points have law $N(0,I_k)$, and the whitened test covariance is bounded by $\tau_* I_k$. Lemma~\ref{lem:nearest} in dimension $k$ gives $C_b n^{-b}$ for the squared, truncated Taylor term, since $b\le2s/r\le2s/k$ and $\|\Gamma^{1/2}\|^2\le\|C_s\|$. Its constant can be maximized over $1\le k\le r$. For $k=0$ the Taylor term vanishes and $I=1$. The rule itself uses Euclidean distances on the observed span.

Conditional on the test point and on all recorded training \emph{input coordinates}, $I$ is fixed. The Gaussian vectors $U_DX_i$ are independent of those coordinates because $S_D$ is a source spectral subspace. They are also independent of the test point. Thus the selected $U_DX_I$ has its original centered law under this conditioning. Averaging gives
\[
 \E\|AU_D(x-X_I)\|^2
 =\operatorname{tr}\!\left(AU_D(C_t+C_s)U_DA^*\right)
 \le r(t_D+\lambda_{D+1}).
\]
Here the index is the comparison index defined using $F$. Conditioning also on the measured derivatives could change the law of the omitted coordinates. Combining the estimates proves \eqref{eq:finiteupper}.

For the projector bound let $w_\pm=(e_2\pm e_{D+1})/\sqrt2$ and $E_\pm=\operatorname{span}\{e_1,w_\pm,e_3,\ldots,e_r\}$, omitting the last list for $r=2$. Take $G_\pm$ to be the scalar baseline \eqref{eq:baseline} in these ordered coordinates, with $y_0=1$. Both spaces contain the leading eigenvector $e_1$, so Lemma~\ref{lem:baseline} gives \eqref{eq:class} for both functions. The reflection $J$ changing the sign of coordinate $D+1$ preserves $P$, fixes $S_D$ pointwise and satisfies $G_-=G_+\circ J$. The chain rule gives identical restricted jets for $G_-$ at $X$ and $G_+$ at $JX$, and the recorded input coordinates agree. The two complete training data sets therefore have the same distribution at every $n$. Since $w_+\perp w_-$ and the remaining directions coincide, $\|P_{E_+}-P_{E_-}\|=1$. The triangle inequality under the common observation law gives \eqref{eq:projbarrier}.

Now assume $C_t=cC_s$. Even if the entire independent test point is available, the average of the two squared risks is at least $\|G_+-G_-\|_{L^2(Q)}^2/4$ by the midpoint identity under that common training law. Write $x_j=\langle x,e_j\rangle$. The difference of the two baselines is
\[
 2a\sin x_1\,\cos(x_2/\sqrt2)\,\sin(x_{D+1}/\sqrt2),
 \qquad a=M/(4L).
\]
The three coordinates are independent under $Q$. Their Gaussian characteristic functions give the lower bound
\[
 \frac{a^2}{8}(1-e^{-2c\lambda_1})(1+e^{-c\lambda_2})(1-e^{-c\lambda_{D+1}}).
\]
Concavity gives $1-e^{-cu}\ge u(1-e^{-c\lambda_1})/\lambda_1$ on $[0,\lambda_1]$. This proves the spectral lower bound with a constant independent of $D$. In the strict subcritical range, \eqref{eq:sharp} gives the other lower term and \eqref{eq:finiteupper} applies at $b=2s/r$. The maximum of the two lower terms is at least half their sum, proving \eqref{eq:sharpfinite}.
\end{proof}

\begin{proof}[Proof of Corollary~\ref{cor:budget}]
If $H_t\subseteq H_s$, Lemma~\ref{lem:douglas} gives finite $\tau_*$. Choose $0<b<\min\{2s/r,1/\tau_*\}$. Since $\lambda_{D+1}\le\operatorname{tr}(C_s)/(D+1)$ and $t_D\le\tau_*\lambda_{D+1}$, taking $D=\max\{r,\lceil n^b\rceil\}$ gives risk $O(n^{-b})$ at cost $O(n^{1+b(s-1)})$. Taking $n$ a sufficiently small constant times $B^{1/(1+b(s-1))}$, rounded down, gives positive polynomial decay in $B$. Conversely $n\le B$ in every admissible design and $R_n$ is nonincreasing, so $R_{\lfloor B\rfloor}\le\mathcal R(B)$. Theorem~\ref{thm:main} gives the necessary inclusion.

Suppose $\lambda_j\asymp j^{-\beta}$ and $C_t=cC_s$. For $0<b<\alpha$, \eqref{eq:finiteupper} is $O(n^{-b}+D^{-\beta})$. Take $D\asymp n^{b/\beta}$. Since $B(n,D)\asymp nD^{s-1}$ uniformly for $n,D\ge r$, choosing $n$ of order $B^{\beta/(\beta+(s-1)b)}$ with a sufficiently small constant gives feasible integers and risk $O(B^{-b\beta/(\beta+(s-1)b)})$. For $h>\alpha$, \eqref{eq:mainlimit} and positivity give $R_n\ge c_h n^{-h}$ for all $n\ge r$. By the reflection bound each feasible pair has risk at least a constant times $\max\{n^{-h},D^{-\beta}\}$. The weighted geometric mean of these terms with first weight $\beta/(\beta+(s-1)h)$ is $(nD^{s-1})^{-h\beta/(\beta+(s-1)h)}$. This gives the reverse exponent bound uniformly over feasible allocations. Let $b\uparrow\alpha$ and $h\downarrow\alpha$ to obtain \eqref{eq:budgetrate}. In the strict subcritical range \eqref{eq:sharpfinite} permits $b=h=\alpha$ throughout.
\end{proof}

\section{A common nondegenerate baseline}\label{sec:baseline}
The lower bounds must preserve all $r$ active directions even when a perturbation is confined to a remote tail. A fixed oscillatory baseline supplies that margin without requiring a uniform lower bound on the source covariance in all directions.

Since $C_s$ is positive, compact and injective, there is a unit eigenvector $e_0$ with $C_s e_0=\lambda e_0$, where $\lambda=\norm{C_s}>0$. Fix any $r$-dimensional subspace $E$ containing $e_0$, extend $e_0$ to an orthonormal basis $e_0,e_1,\ldots,e_d$ of $E$, and let
\[
 Ax=(\ip x{e_0},\ip x{e_1},\ldots,\ip x{e_d})=(u,v_1,\ldots,v_d).
\]
For $X\sim P$, the variable $U=\ip X{e_0}$ has law $N(0,\lambda)$ and is independent of $V=(\ip X{e_j})_{j=1}^d$. The components of $V$ need not be independent. Choose a unit vector $y_0\in Y$ and set
\begin{equation}\label{eq:baseline}
 F(u,v)=\sin u+\sum_{j=1}^d\sin(ju)\sin v_j,
 \quad h_0(u,v)=aF(u,v)y_0,\quad a=\frac M{4L}.
\end{equation}

\begin{lemma}\label{lem:baseline}
The matrix $B_\lambda$ in \eqref{eq:gram} is positive definite. The link $h_0$ satisfies
\begin{equation}\label{eq:baselinebounds}
 \norm{h_0}_{C_b^s}\le M/4,\quad
 \E\norm{Dh_0(AX)\xi}^2\ge4\gamma_*\norm\xi^2
 \quad(\xi\in\R^r).
\end{equation}
The constants are the same for every choice of $E$ containing $e_0$.
\end{lemma}
\begin{proof}
The Gaussian characteristic function gives
\[
 B_\lambda(j,k)=\E[\sin(jU)\sin(kU)].
\]
If its quadratic form vanishes at $c\in\R^d$, then the continuous function $\sum_jc_j\sin(ju)$ vanishes for Gaussian-almost every $u$, hence everywhere because the Gaussian density is strictly positive. Orthogonality of the sine functions on $[-\pi,\pi]$ gives $c=0$. Thus $\nu>0$.

Use $\sin(ju)\sin v_j=\tfrac12[\cos(ju-v_j)-\cos(ju+v_j)]$. For every $0\le k\le s$, the norm of the $k$th derivative of each summand is at most $(j^2+1)^{k/2}\le(j^2+1)^{s/2}$. The term $\sin u$ contributes at most one. This proves the first bound in \eqref{eq:baselinebounds}.

Write $F_u=\cos U+\sum_j j\cos(jU)\sin V_j$ and $F_{v_j}=\sin(jU)\cos V_j$. Symmetry of $U$ gives $\E(F_uF_{v_j})=0$. Conditional on $U$, the sum involving $\sin V_j$ has mean zero, so
\[
 \E F_u^2\ge\E\cos^2 U\ge\tfrac12.
\]
For $b\in\R^d$, conditioning on $V$ and using the Gram matrix yields
\[
 \E\left(\sum_jb_j\sin(jU)\cos V_j\right)^2
 \ge\nu\sum_jb_j^2\E\cos^2 V_j
 \ge\tfrac\nu2\norm b^2.
\]
The last inequality uses only that each $V_j$ is centered Gaussian. Since $\nu\le1$, the full gradient covariance of $F$ is at least $(\nu/2)I_r$. Multiplication by $a^2$ gives the baseline energy bound
\[
 a^2\nu/2=\frac{M^2\nu}{32L^2}.
\]
We choose the admissible threshold to be one quarter of this bound:
\[
 \gamma_*=\frac14\left(\frac{M}{4L}\right)^2\frac{\nu}{2}
 =\frac{M^2\nu}{128L^2}.
\]
Thus $128=4^2\cdot2\cdot4$ records the amplitude normalization, the gradient bound and the perturbation margin. In particular, the baseline has energy at least $4\gamma_*$. Its directional derivative has $L^2$ norm at least $2\sqrt{\gamma_*}\norm{\xi}$, leaving a margin of $\sqrt{\gamma_*}\norm{\xi}$ for the perturbations in the next lemma.
\end{proof}

\begin{lemma}[Stability under smooth perturbations]\label{lem:perturb}
Let $\eta=\sqrt{\gamma_*}$. If $f:\R^r\to Y$ is $C^s$ with $\norm f_{C_b^s}\le\eta$, then $(h_0+f)\circ A$ belongs to $\Gcal$ for every $0<\gamma\le\gamma_*$. In particular the class is nonempty.
\end{lemma}
\begin{proof}
Equation~\eqref{eq:threshold} implies $\eta\le M/4$, so $\norm{h_0+f}_{C_b^s}\le M/2\le M$. For $\xi\in\R^r$, the reverse triangle inequality in $L^2(P;Y)$ gives
\[
 \bigl(\E\norm{D(h_0+f)(AX)\xi}^2\bigr)^{1/2}
 \ge2\sqrt{\gamma_*}\norm\xi-\eta\norm\xi
 =\sqrt{\gamma_*}\norm\xi.
\]
The coisometry identifies $\R^r$ isometrically with $E$, proving the excitation condition.
\end{proof}

Since $r\ge2$, any given direction belongs to some $r$-dimensional subspace containing $e_0$. The uniform margin from Lemma~\ref{lem:baseline} therefore applies to each directional construction below.
\section{Lower bounds for full-jet recovery}\label{sec:lower}
Throughout this section assume $0<\gamma\le\gamma_*$ as in Theorem~\ref{thm:main}. If two functions have identical observed jets whenever the sample avoids a set, their data, and hence the conditional output law of any Markov learner, are identical on that event. For a Hilbert-valued output $w$ and two alternative values $g_0\pm b$,
\begin{equation}\label{eq:pair}
 \tfrac12\bigl(\norm{w-g_0-b}^2+\norm{w-g_0+b}^2\bigr)
 =\norm{w-g_0}^2+\norm b^2\ge\norm b^2.
\end{equation}
Integration preserves this inequality for arbitrary randomized learners. The input points themselves are independent of the alternative, since the source law is fixed.

\subsection{The local smoothness obstruction}
\begin{proposition}\label{prop:central}
There is $c_0>0$ such that $R_n\ge c_0n^{-2s/r}$ for every $n\ge1$.
\end{proposition}
\begin{proof}
Fix one subspace $E$ and the map $A$ used in Section~\ref{sec:baseline}. The target marginal $A_\#Q$ is a nondegenerate Gaussian on $\R^r$. Its density is bounded below by a positive constant on the compact cube $[-1,2]^r$.

Choose a $C^\infty$ scalar bump $\phi$ supported in $B(0,1/4)$, constant equal to some $\kappa_0>0$ on $B(0,1/8)$, and satisfying $\norm\phi_{C_b^s}\le1$. Such a bump is obtained by scaling the amplitude of a fixed smooth cutoff. Set
\[
 m=\left\lceil(2n)^{1/r}\right\rceil,\quad \delta=m^{-1},\quad
 \mathcal I=\{0,\ldots,m-1\}^r,\quad J=m^r,
 \quad z_j=\delta j\ (j\in\mathcal I).
\]
The balls $B(z_j,\delta/4)$ have disjoint closures. For each sign vector $\varepsilon\in\{-1,1\}^{\mathcal I}$ define
\[
 f_\varepsilon(z)=\eta\delta^s\sum_{j\in\mathcal I}
 \varepsilon_j\phi((z-z_j)/\delta)y_0,
 \qquad G_\varepsilon=(h_0+f_\varepsilon)\circ A.
\]
At any point, at most one bump contributes to a derivative. Since $\delta\le1$, every derivative through order $s$ is bounded by $\eta$. Lemma~\ref{lem:perturb} therefore puts all these maps in the same class $\Gcal$.

Give the signs independent symmetric distributions. For each fixed configuration of input points, at most $n$ cells $B(z_j,\delta/4)$ contain a point $AX_i$. For every other cell, all derivatives of that bump vanish at every observed point, so its sign is absent from the data. Pairing opposite signs and applying \eqref{eq:pair} on the core $B(z_j,\delta/8)$ shows that the average risk contributed by this cell is at least
\[
 \eta^2\kappa_0^2\delta^{2s}\,
 Q\{x:Ax\in B(z_j,\delta/8)\}
 \ge c\eta^2\delta^{2s+r}.
\]
This argument holds conditional on the inputs, after averaging the other signs and the learner's output. Since $J\ge2n$, at least $J-n\ge J/2$ cells remain unobserved. A supremum over functions is at least this sign-average risk. Thus every learner has worst-case risk at least
\[
 c'\eta^2\delta^{2s+r}J=c'\eta^2m^{-2s}.
\]
Finally $m\le2(2n)^{1/r}$ for $n\ge1$. Absorbing the fixed factors proves the claim. This also proves $R_n>0$ at every positive sample size.
\end{proof}

\subsection{The directional tail obstruction}
\begin{proposition}\label{prop:tail}
For every $v\ne0$, put $\tau(v)=\ip{C_t v}v/\ip{C_s v}v$. For every $b>1/\tau(v)$ there is $c_{v,b}>0$ such that $R_n\ge c_{v,b}n^{-b}$ for all $n\ge1$. Consequently \eqref{eq:maintail} holds for every $b>1/\tau_*$.
\end{proposition}
\begin{proof}
Normalize $w=v/\sqrt{\ip{C_s v}v}$ so that $\ip{C_s w}w=1$ and $\ip{C_t w}w=\tau(v)=:\tau>0$. Since $r\ge2$ and $\dim H\ge r$, choose $E$ of dimension $r$ containing both $e_0$ and $w$, and form the baseline on this $E$. The constants $\gamma_*$ and $\eta$ are unchanged.

Choose a scalar $C^\infty$ bump $\psi$ supported in $(-1/4,1/4)$, constant $\kappa_1>0$ on $[-1/8,1/8]$, with $\norm\psi_{C_b^s}\le1$. Put
\[
 t_n=\sqrt{2\log(2n)},\qquad B_w=\max\{1,\norm w^s\},\qquad a_w=\eta/B_w,
\]
and define
\[
 G_\pm(x)=h_0(Ax)\pm a_w\psi(\ip w x-t_n-1)y_0.
\]
Because $w\in E$, these perturbations are links through $A$. Their $j$th derivative norms are at most $a_w\norm w^j\le\eta$ for $0\le j\le s$. Lemma~\ref{lem:perturb} gives $G_\pm\in\Gcal$.

Under $P$, $\ip wX$ is standard normal. The Chernoff estimate and the union bound give
\[
 \PP\{\ip w{X_i}\le t_n\text{ for all }i\}
 \ge1-ne^{-t_n^2/2}=\tfrac12.
\]
On this event the two functions have identical jets at all observation points. Under $Q$, the coordinate $\ip wx$ has law $N(0,\tau)$. On the target interval
\[
 I_n=[t_n+7/8,t_n+9/8]
\]
the perturbation equals $a_w\kappa_1 y_0$. Applying \eqref{eq:pair} and using the Gaussian density on this positive interval gives
\begin{equation}\label{eq:tailraw}
 R_n\ge\frac{a_w^2\kappa_1^2}{8\sqrt{2\pi\tau}}
 \exp\left(-\frac{(t_n+9/8)^2}{2\tau}\right).
\end{equation}
Now let $b\tau>1$ and put $a_0=9/8$. Young's inequality yields
\[
 (t+a_0)^2\le b\tau t^2+
 \frac{a_0^2b\tau}{b\tau-1}\qquad(t\ge0).
\]
Substituting $t=t_n$ into \eqref{eq:tailraw} gives a positive constant times $(2n)^{-b}$, uniformly in $n$.

Finally, if $b>1/\tau_*$, the definition of the supremum supplies a direction with $\tau(v)>1/b$. This is also true when $\tau_*=\infty$. Applying the directional bound and absorbing $2^{-b}$ proves the assertion.
\end{proof}

For each $b>1/\tau_*$ we fix the direction before varying $n$. The amplitude $a_w$ can thus depend on the source variance in that direction without affecting the exponent.

\section{Cameron-Martin inclusion and the minimax exponent}\label{sec:cm}
We include the relevant range-inclusion argument to make the connection between Gaussian geometry and the rate criterion explicit.

\begin{lemma}\label{lem:douglas}
For the covariance operators in Section~\ref{sec:model}, the following are equivalent:
\begin{enumerate}
\item $\tau_*<\infty$,
\item $C_t\preceq cC_s$ for some finite $c$,
\item $H_t\subseteq H_s$.
\end{enumerate}
If these hold, the inclusion $\iota:H_t\to H_s$ is bounded and $\norm\iota^2=\tau_*$.
\end{lemma}
\begin{proof}
The first two statements are equivalent by definition. Write $S=C_s^{1/2}$ and $R=C_t^{1/2}$. Both are self-adjoint and injective with dense ranges.

If $C_t\preceq cC_s$, define $B$ on $\ran S$ by $B(Sv)=Rv$. This is well defined and bounded, because $\norm{Rv}^2\le c\norm{Sv}^2$. It extends to a bounded operator on $H$. The equality $BS=R$ gives $SB^*=R$ by taking adjoints. Hence $\ran R\subseteq\ran S$.

Conversely, suppose $\ran R\subseteq\ran S$. The operator $U=S^{-1}R$ is defined on all of $H$ and has closed graph: if $x_j\to x$ and $Ux_j\to y$, then $Sy=Rx$, so $y=Ux$. The closed graph theorem makes $U$ bounded. Since $R=SU$, self-adjointness gives $R=U^*S$, whence $\norm{Rv}^2\le\norm U^2\norm{Sv}^2$. Thus $\tau_*\le\norm U^2$.

The isometric identifications $H\to H_t$, $x\mapsto Rx$, and $H\to H_s$, $x\mapsto Sx$, show that $\norm\iota=\norm U$. In the first construction with $c=\tau_*$, injectivity of $S$ gives $U=B^*$ and $\norm U^2\le\tau_*$. Equality follows. This is the positive self-adjoint case of Douglas' factorization theorem \citep{douglas}.
\end{proof}

\begin{proof}[Proof of Theorem~\ref{thm:main}]
Lemmas~\ref{lem:baseline} and \ref{lem:perturb} give nonemptiness. Proposition~\ref{prop:central} gives positivity, and the zero predictor gives $R_n\le M^2$. Propositions~\ref{prop:upper}, \ref{prop:central} and \ref{prop:tail} prove the stated upper and lower envelopes.

Let $a=2s/r$ and $\alpha=\min\{a,1/\tau_*\}$. If $\alpha>0$, each $0<b<\alpha$ is allowed in the upper envelope. Hence
\[
 \liminf_{n\to\infty}\frac{-\log(R_n/M^2)}{\log n}\ge b.
\]
Letting $b\uparrow\alpha$ gives the lower bound $\alpha$ for the limit inferior. If $\alpha=0$, the same lower bound follows directly from $R_n\le M^2$.

The central lower envelope gives a limit superior at most $a$. The directional envelope gives a limit superior at most $b$ for every $b>1/\tau_*$. Taking the infimum over such $b$ proves \eqref{eq:mainlimit}, including the infinite-ratio case.

If $H_t\subseteq H_s$, Lemma~\ref{lem:douglas} gives $\tau_*<\infty$, and the upper envelope supplies some positive power. If $\tau_*=\infty$ and an eventual upper bound $R_n\le Cn^{-b}$ held with $b>0$, Proposition~\ref{prop:tail} with exponent $b/2$ would give $c n^{-b/2}\le Cn^{-b}$ for all sufficiently large $n$, a contradiction. This proves the equivalence in part~4. Finally, if $a\tau_*<1$, the upper envelope applies at $b=a$ and matches Proposition~\ref{prop:central}, proving \eqref{eq:sharp}.
\end{proof}

\section{Examples and scope}\label{sec:examples}
The first three examples vary the target covariance while keeping the source fixed. They show how equivalence, singularity and the size of the variance ratio enter the recovery bounds. The last example specializes the exponent to values and first derivatives.
\subsection{Equivalent laws can have arbitrarily small exponents}
Let $(e_j)_{j\ge1}$ be an orthonormal basis of an infinite-dimensional $H$ and let $C_s e_j=\lambda_j e_j$, with $\lambda_j>0$ and $\sum_j\lambda_j<\infty$. Fix $c>1$ and set
\[
 C_t e_1=c\lambda_1e_1,\qquad C_t e_j=\lambda_je_j\quad(j\ge2).
\]
The two measures have the same law on $e_1^\perp$, and their first-coordinate Gaussian densities are mutually absolutely continuous. Their product laws are therefore equivalent. However, $\tau_*=c$ and Theorem~\ref{thm:main} gives exponent $\min\{2s/r,1/c\}$. This exponent can be arbitrarily small within equivalent Gaussian pairs. Equivalence alone provides no quantitative lower bound on the exponent across such pairs.

\subsection{Singular laws can attain the smoothness rate}
With the same $C_s$, take $C_t=cC_s$, where $c>0$ and $c\ne1$. The Cameron-Martin spaces agree as sets and $\tau_*=c$. The two Gaussian measures are mutually singular. Indeed, under $P$ the normalized coordinates $\ip x{e_j}/\sqrt{\lambda_j}$ are iid $N(0,1)$, whereas under $Q$ they are iid $N(0,c)$. The strong law gives
\[
 \frac1m\sum_{j=1}^m\frac{\abs{\ip x{e_j}}^2}{\lambda_j}
 \longrightarrow 1\quad P\text{-almost surely},\qquad
 \longrightarrow c\quad Q\text{-almost surely}.
\]
These disjoint measurable events prove singularity. Choosing $0<c<\min\{1,r/(2s)\}$ nevertheless gives $R_n\asymp n^{-2s/r}$. This example also shows why an ambient likelihood-ratio assumption would exclude admissible pairs with the sharp rate.

\subsection{Failure of every positive polynomial rate}
Take $\lambda_j=2^{-j}$ and $C_t e_j=2^{-\theta j}e_j$ with $0<\theta<1$. Both covariance operators are positive, injective and trace class, while their directional ratios are $2^{(1-\theta)j}$. Thus $\tau_*=\infty$ and $H_t\not\subseteq H_s$. For every fixed $r,s\ge2$ and every $0<\gamma\le\gamma_*$, Theorem~\ref{thm:main} excludes all positive polynomial upper bounds on $R_n$. The lower-bound functions still depend on only $r$ coordinates. The adverse active subspace is selected from an infinite family of possibilities.

\subsection{The two-index, second-order case}
For $r=s=2$, one has $d=1$, $L=3$ and $\nu=(1-e^{-2\lambda})/2$. Substitution in \eqref{eq:threshold}, with $2304=128\cdot2\cdot3^2$, gives
\[
 0<\gamma\le\frac{M^2(1-e^{-2\lambda})}{2304}.
\]
In the full-jet benchmark each site supplies a value and the entire first derivative. The exponent in \eqref{eq:mainlimit} is $\min\{2,1/\tau_*\}$, with the sharp squared-error order $n^{-2}$ whenever $\tau_*<1/2$. For equal source and target laws, the exponent is one. The Gaussian tails remain relevant even though the link has bounded second derivatives and all first derivatives are observed. Corollary~\ref{cor:sites} then gives a site-count exponent of two for relative root-mean-square accuracy. For the cost of observing individual coordinates and derivatives under a smaller target covariance, see \eqref{eq:allocationexample}.

\subsection{Allocating measurements across sites and coordinates}
The same $D$ coordinates are recorded at every site in \eqref{eq:finiteobs}. The two functions related by reflection in the proof of Theorem~\ref{thm:finite} give the same distribution of training records for every sample size, although their active projectors are one unit apart in operator norm. Under $C_t=cC_s$ with $0<c<r/(2s)$, the corresponding contribution to prediction error has order $\lambda_{D+1}$. Recording more coordinates reduces this error even as the uniform projector bound \eqref{eq:projbarrier} persists.

Corollary~\ref{cor:budget} counts exact scalar readings for one prediction, excluding arithmetic and precision costs. With $\lambda_j\asymp j^{-\beta}$, $\beta>1$, and $0<c<r/(2s)$, the optimal order follows by balancing $n^{-2s/r}$ against $D^{-\beta}$ at a cost of order $nD^{s-1}$. For $c\ge r/(2s)$ the proof balances $D^{-\beta}$ against $n^{-b}$ for $b$ approaching $1/c$ from below. The resulting exponents converge to the budget exponent in \eqref{eq:budgetrate}.

\appendix
\section{Formal statement and reproducibility}\label{app:lean}

\paragraph{Online Resource 1.} The Lean~4 development proves Theorems~\ref{thm:finite} and~\ref{thm:main} and Corollaries~\ref{cor:budget} and~\ref{cor:sites}. For the finite experiment, the formal record uses one scalar per multiset of coordinate indices in \eqref{eq:finiteobs}. Symmetry and multilinearity allow a learner to recover the derivatives restricted to the recorded subspace. The two representations have the same minimax risk, including for randomized learners. The proof of the projector bound uses a tilted direction. For the prediction lower bound the formal proof uses a separate pair with one direction entirely in the omitted subspace. For Corollary~\ref{cor:sites}, the formal proof defines the first feasible positive site count, allowing infinity, and inverts the full-jet risk bounds at the squared tolerance $M^2\varepsilon^2$.

The full-jet formalization uses $r=d+1$ with $d\ge1$ and $s=k+1>1$. It derives compactness of the covariance operators from the Gaussian laws. The theorem map in Online Resource~1 identifies the intermediate results that give the upper and lower bounds in Theorem~\ref{thm:main}.

The formal definition of the Cameron-Martin set uses the equivalent dual-variance description
\begin{equation}\label{eq:dualcm}
 \left\{h\in H:\exists c\ge0,\ \abs{\ip h v}\le c\sqrt{\ip{Cv}v}\ \text{for every }v\in H\right\}
 =\ran C^{1/2}.
\end{equation}
For completeness, if $h=C^{1/2}u$, the bound follows from Cauchy-Schwarz. Conversely, the bound defines a bounded linear functional $C^{1/2}v\mapsto\ip h v$ on the dense range of $C^{1/2}$. Extending it to $H$ and applying the Riesz representation theorem gives $h=C^{1/2}u$. This equality and the inclusion criterion are included in the formal development.

The formalized results were checked with Lean~4.34.0 and mathlib revision \nolinkurl{5ed2965256430c3649e86755f9576b54eca72435}. The only axioms reported for these four results are \texttt{propext}, \texttt{Classical.choice} and \texttt{Quot.sound}. The supplement distinguishes the source-integrity check, Lean compilation, axiom reporting and kernel replay.

\section*{Statements and Declarations}
\paragraph{Funding} The author received no funds, grants, or other support for this work.
\paragraph{Competing interests} The author has no relevant financial or non-financial interests to disclose.
\paragraph{Author contributions} Sejun Oh is the sole author.
\paragraph{Data and code availability} Online Resource~1 provides proof sources for Theorems~\ref{thm:finite} and~\ref{thm:main} and Corollaries~\ref{cor:budget} and~\ref{cor:sites}, a theorem map, pinned dependencies and verification instructions.

\end{document}